\documentclass[12pt]{article}

\usepackage{amsmath, amsthm, amssymb, tikz, hyperref, enumitem,array,mathtools}
\usepackage{amsfonts}
\usepackage{fullpage}

\newtheorem{theorem}{Theorem}
\newtheorem{proposition}[theorem]{Proposition}

\newtheorem{corollary}[theorem]{Corollary}

\theoremstyle{definition}

\newcommand\I{{\mathcal{I}}} 
\renewcommand\S{{\mathcal{S}}}

\title{A non-pure complex of pattern-avoiding injective words}

\author{Sergi Elizalde~\thanks{Department of Mathematics, Dartmouth College, Hanover, NH, USA. 
{\tt sergi.elizalde@dartmouth.edu}.} }

\date{}

\begin{document}

\maketitle

\begin{abstract}
In the study of the complexes of pattern-avoiding injective words, Elizalde, Hanlon and Hersh recently
proved that the complex of $\sigma$-avoiding injective words is pure (i.e., all its maximal faces have the same dimension) for large classes of patterns $\sigma$, and they posed the question of whether there exists any  pattern $\sigma$ for which this complex is not pure.

In this note we provide the first known instance of such a pattern. We show that, for $\sigma=325614$, the complex of $\sigma$-avoiding injective words over an alphabet of size $15$ is not pure. 

The problem is equivalent to the following innocuous-sounding question about permutation patterns: is there a pattern $\sigma$, a $\sigma$-avoiding permutation $\pi\in\S_m$ and an integer $j$ between $1$ and $m+1$ such that it is not possible to insert $j$ in $\pi$ (adding $1$ to the entries greater than or equal to $j$) while preserving the $\sigma$-avoidance condition? Our construction shows that there is indeed such a triple $\sigma,\pi,j$.
\end{abstract}

\section{The complex of pattern-avoiding injective words}

An injective word over the alphabet $[n]\coloneqq\{1,2,\dots,n\}$ is a word with no repeated letters. Denote by $\S_n$ the set of permutations of $[n]$, which are injective words of length $n$.
A {\em subsequence} of an injective word $w=w_1w_2\dots w_m$ is any injective word of the form $w_{i_1}w_{i_2}\dots w_{i_k}$ with $i_1<i_2<\dots<i_k$.

Given an injective word $w$ and a permutation $\sigma\in\S_k$  (often called a {\em pattern}), we say that $w$ {\em contains} $\sigma$ if $w$ has a subsequence whose entries are in the same relative order as $\sigma_1\sigma_2\dots\sigma_k$; such a subsequence is called an {\em occurrence} of~$\sigma$. Otherwise, we say that $w$ {\em avoids}~$\sigma$.
We use the convention that all patterns have length at least~$2$, to avoid degenerate cases.

\begin{figure}[htb]
\resizebox{\textwidth}{!}{
\begin{tikzpicture}[
  x=6mm, y=6mm,
  v/.style={draw, rounded corners=2pt, inner sep=2pt, font=\normalsize},
  r0/.style={v, fill=white},
  r1/.style={v, fill=white},
  r2/.style={v, fill=white},
  r3/.style={v, fill=white},
  r4/.style={v, fill=white},
  e/.style={draw=black, line width=0.4pt},
]
\node[r0] (ne) at (0.00,1.50) {$\epsilon$};
\node[r1] (n1) at (-4.80,4) {1};
\node[r1] (n2) at (-1.60,4) {2};
\node[r1] (n3) at (1.60,4) {3};
\node[r1] (n4) at (4.80,4) {4};
\node[r2] (n12) at (-12.65,7.20) {12};
\node[r2] (n13) at (-10.35,7.20) {13};
\node[r2] (n14) at (-8.05,7.20) {14};
\node[r2] (n21) at (-5.75,7.20) {21};
\node[r2] (n23) at (-3.45,7.20) {23};
\node[r2] (n24) at (-1.15,7.20) {24};
\node[r2] (n31) at (1.15,7.20) {31};
\node[r2] (n32) at (3.45,7.20) {32};
\node[r2] (n34) at (5.75,7.20) {34};
\node[r2] (n41) at (8.05,7.20) {41};
\node[r2] (n42) at (10.35,7.20) {42};
\node[r2] (n43) at (12.65,7.20) {43};
\node[r3] (n123) at (-14.25,10.80) {123};
\node[r3] (n124) at (-12.75,10.80) {124};
\node[r3] (n134) at (-11.25,10.80) {134};
\node[r3] (n213) at (-9.75,10.80) {213};
\node[r3] (n214) at (-8.25,10.80) {214};
\node[r3] (n231) at (-6.75,10.80) {231};
\node[r3] (n234) at (-5.25,10.80) {234};
\node[r3] (n241) at (-3.75,10.80) {241};
\node[r3] (n312) at (-2.25,10.80) {312};
\node[r3] (n314) at (-0.75,10.80) {314};
\node[r3] (n321) at (0.75,10.80) {321};
\node[r3] (n324) at (2.25,10.80) {324};
\node[r3] (n341) at (3.75,10.80) {341};
\node[r3] (n342) at (5.25,10.80) {342};
\node[r3] (n412) at (6.75,10.80) {412};
\node[r3] (n413) at (8.25,10.80) {413};
\node[r3] (n421) at (9.75,10.80) {421};
\node[r3] (n423) at (11.25,10.80) {423};
\node[r3] (n431) at (12.75,10.80) {431};
\node[r3] (n432) at (14.25,10.80) {432};
\node[r4] (n1234) at (-13.65,14.40) {1234};
\node[r4] (n2134) at (-11.55,14.40) {2134};
\node[r4] (n2314) at (-9.45,14.40) {2314};
\node[r4] (n2341) at (-7.35,14.40) {2341};
\node[r4] (n3124) at (-5.25,14.40) {3124};
\node[r4] (n3214) at (-3.15,14.40) {3214};
\node[r4] (n3241) at (-1.05,14.40) {3241};
\node[r4] (n3412) at (1.05,14.40) {3412};
\node[r4] (n3421) at (3.15,14.40) {3421};
\node[r4] (n4123) at (5.25,14.40) {4123};
\node[r4] (n4213) at (7.35,14.40) {4213};
\node[r4] (n4231) at (9.45,14.40) {4231};
\node[r4] (n4312) at (11.55,14.40) {4312};
\node[r4] (n4321) at (13.65,14.40) {4321};
\draw[e] (n1.south) -- (ne.north);
\draw[e] (n2.south) -- (ne.north);
\draw[e] (n3.south) -- (ne.north);
\draw[e] (n4.south) -- (ne.north);
\draw[e] (n12.south) -- (n1.north);
\draw[e] (n13.south) -- (n1.north);
\draw[e] (n14.south) -- (n1.north);
\draw[e] (n21.south) -- (n1.north);
\draw[e] (n31.south) -- (n1.north);
\draw[e] (n41.south) -- (n1.north);
\draw[e] (n12.south) -- (n2.north);
\draw[e] (n21.south) -- (n2.north);
\draw[e] (n23.south) -- (n2.north);
\draw[e] (n24.south) -- (n2.north);
\draw[e] (n32.south) -- (n2.north);
\draw[e] (n42.south) -- (n2.north);
\draw[e] (n13.south) -- (n3.north);
\draw[e] (n23.south) -- (n3.north);
\draw[e] (n31.south) -- (n3.north);
\draw[e] (n32.south) -- (n3.north);
\draw[e] (n34.south) -- (n3.north);
\draw[e] (n43.south) -- (n3.north);
\draw[e] (n14.south) -- (n4.north);
\draw[e] (n24.south) -- (n4.north);
\draw[e] (n34.south) -- (n4.north);
\draw[e] (n41.south) -- (n4.north);
\draw[e] (n42.south) -- (n4.north);
\draw[e] (n43.south) -- (n4.north);
\draw[e] (n123.south) -- (n12.north);
\draw[e] (n124.south) -- (n12.north);
\draw[e] (n312.south) -- (n12.north);
\draw[e] (n412.south) -- (n12.north);
\draw[e] (n123.south) -- (n13.north);
\draw[e] (n134.south) -- (n13.north);
\draw[e] (n213.south) -- (n13.north);
\draw[e] (n413.south) -- (n13.north);
\draw[e] (n124.south) -- (n14.north);
\draw[e] (n134.south) -- (n14.north);
\draw[e] (n214.south) -- (n14.north);
\draw[e] (n314.south) -- (n14.north);
\draw[e] (n213.south) -- (n21.north);
\draw[e] (n214.south) -- (n21.north);
\draw[e] (n231.south) -- (n21.north);
\draw[e] (n241.south) -- (n21.north);
\draw[e] (n321.south) -- (n21.north);
\draw[e] (n421.south) -- (n21.north);
\draw[e] (n123.south) -- (n23.north);
\draw[e] (n213.south) -- (n23.north);
\draw[e] (n231.south) -- (n23.north);
\draw[e] (n234.south) -- (n23.north);
\draw[e] (n423.south) -- (n23.north);
\draw[e] (n124.south) -- (n24.north);
\draw[e] (n214.south) -- (n24.north);
\draw[e] (n234.south) -- (n24.north);
\draw[e] (n241.south) -- (n24.north);
\draw[e] (n324.south) -- (n24.north);
\draw[e] (n231.south) -- (n31.north);
\draw[e] (n312.south) -- (n31.north);
\draw[e] (n314.south) -- (n31.north);
\draw[e] (n321.south) -- (n31.north);
\draw[e] (n341.south) -- (n31.north);
\draw[e] (n431.south) -- (n31.north);
\draw[e] (n312.south) -- (n32.north);
\draw[e] (n321.south) -- (n32.north);
\draw[e] (n324.south) -- (n32.north);
\draw[e] (n342.south) -- (n32.north);
\draw[e] (n432.south) -- (n32.north);
\draw[e] (n134.south) -- (n34.north);
\draw[e] (n234.south) -- (n34.north);
\draw[e] (n314.south) -- (n34.north);
\draw[e] (n324.south) -- (n34.north);
\draw[e] (n341.south) -- (n34.north);
\draw[e] (n342.south) -- (n34.north);
\draw[e] (n241.south) -- (n41.north);
\draw[e] (n341.south) -- (n41.north);
\draw[e] (n412.south) -- (n41.north);
\draw[e] (n413.south) -- (n41.north);
\draw[e] (n421.south) -- (n41.north);
\draw[e] (n431.south) -- (n41.north);
\draw[e] (n342.south) -- (n42.north);
\draw[e] (n412.south) -- (n42.north);
\draw[e] (n421.south) -- (n42.north);
\draw[e] (n423.south) -- (n42.north);
\draw[e] (n432.south) -- (n42.north);
\draw[e] (n413.south) -- (n43.north);
\draw[e] (n423.south) -- (n43.north);
\draw[e] (n431.south) -- (n43.north);
\draw[e] (n432.south) -- (n43.north);
\draw[e] (n1234.south) -- (n123.north);
\draw[e] (n4123.south) -- (n123.north);
\draw[e] (n1234.south) -- (n124.north);
\draw[e] (n3124.south) -- (n124.north);
\draw[e] (n1234.south) -- (n134.north);
\draw[e] (n2134.south) -- (n134.north);
\draw[e] (n2134.south) -- (n213.north);
\draw[e] (n4213.south) -- (n213.north);
\draw[e] (n2134.south) -- (n214.north);
\draw[e] (n2314.south) -- (n214.north);
\draw[e] (n3214.south) -- (n214.north);
\draw[e] (n2314.south) -- (n231.north);
\draw[e] (n2341.south) -- (n231.north);
\draw[e] (n4231.south) -- (n231.north);
\draw[e] (n1234.south) -- (n234.north);
\draw[e] (n2134.south) -- (n234.north);
\draw[e] (n2314.south) -- (n234.north);
\draw[e] (n2341.south) -- (n234.north);
\draw[e] (n2341.south) -- (n241.north);
\draw[e] (n3241.south) -- (n241.north);
\draw[e] (n3124.south) -- (n312.north);
\draw[e] (n3412.south) -- (n312.north);
\draw[e] (n4312.south) -- (n312.north);
\draw[e] (n2314.south) -- (n314.north);
\draw[e] (n3124.south) -- (n314.north);
\draw[e] (n3214.south) -- (n314.north);
\draw[e] (n3214.south) -- (n321.north);
\draw[e] (n3241.south) -- (n321.north);
\draw[e] (n3421.south) -- (n321.north);
\draw[e] (n4321.south) -- (n321.north);
\draw[e] (n3124.south) -- (n324.north);
\draw[e] (n3214.south) -- (n324.north);
\draw[e] (n3241.south) -- (n324.north);
\draw[e] (n2341.south) -- (n341.north);
\draw[e] (n3241.south) -- (n341.north);
\draw[e] (n3412.south) -- (n341.north);
\draw[e] (n3421.south) -- (n341.north);
\draw[e] (n3412.south) -- (n342.north);
\draw[e] (n3421.south) -- (n342.north);
\draw[e] (n3412.south) -- (n412.north);
\draw[e] (n4123.south) -- (n412.north);
\draw[e] (n4312.south) -- (n412.north);
\draw[e] (n4123.south) -- (n413.north);
\draw[e] (n4213.south) -- (n413.north);
\draw[e] (n3421.south) -- (n421.north);
\draw[e] (n4213.south) -- (n421.north);
\draw[e] (n4231.south) -- (n421.north);
\draw[e] (n4321.south) -- (n421.north);
\draw[e] (n4123.south) -- (n423.north);
\draw[e] (n4213.south) -- (n423.north);
\draw[e] (n4231.south) -- (n423.north);
\draw[e] (n4231.south) -- (n431.north);
\draw[e] (n4312.south) -- (n431.north);
\draw[e] (n4321.south) -- (n431.north);
\draw[e] (n4312.south) -- (n432.north);
\draw[e] (n4321.south) -- (n432.north);
\end{tikzpicture}
}
\caption{The face poset of the complex $\I^{132}_4$.}
\label{fig:132poset}
\end{figure}
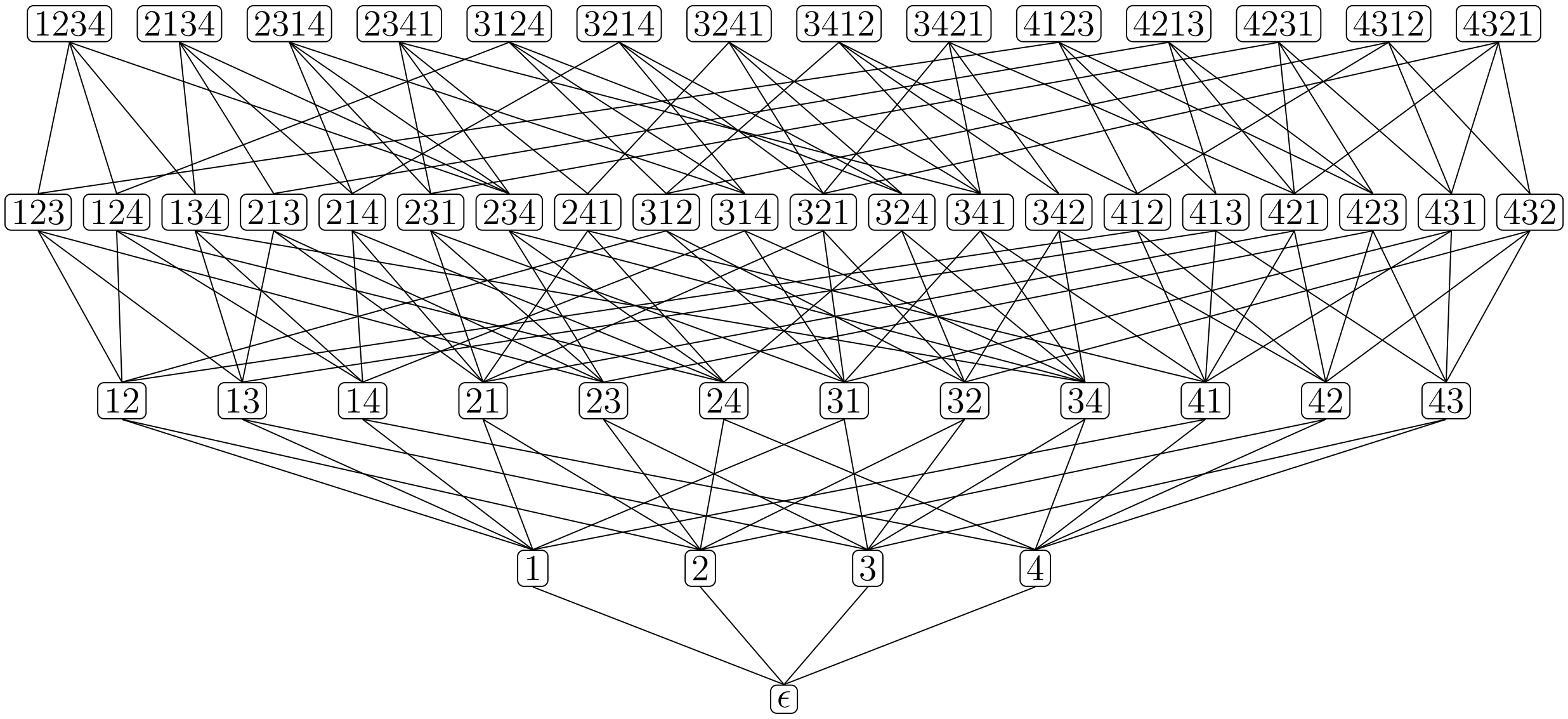

For a given pattern $\sigma\in\S_k$, the complex of $\sigma$-avoiding injective words over $[n]$, denoted by $\I^\sigma_n$, is a Boolean cell complex (see~\cite{Bj}) whose faces are all the $\sigma$-avoiding injective words over the alphabet $[n]$. 
A face $w$ is contained in the closure of another face $w'$ if and only if $w$ is a subsequence of $w'$. See Figure~\ref{fig:132poset} for an example of the face poset of $\I^{132}_4$.

Complexes of pattern-avoiding injective words $\I^\sigma_n$ were introduced in~\cite{EHH} as a variation of the well-studied complex of injective words \cite{BW,Fa,WebbR}, which has applications to the study of group cohomology, and it is closely related to the random-to-random  Markov chain~\cite{Hanlon-Hersh2}.  Some topological and enumerative properties of $\I^\sigma_n$ are studied in~\cite{EHH}.

Recall that a complex is {\em pure} if all its maximal faces have the same dimension. In terms of the face poset, this means that the maximal elements have the same rank, as in Figure~\ref{fig:132poset}. In~\cite{EHH}, Elizalde, Hanlon and Hersh prove that the complex $\I^\sigma_n$ is pure of dimension $n-1$ for large classes of patterns $\sigma$, including all patterns that start or end with their smallest or largest entry, and all patterns that do not contain both a consecutive ascent (i.e., an entry $i$ immediately followed by $i+1$) and a consecutive descent. This includes all patterns of length up to $4$ and many of length $5$. 
In~\cite{EHH}, the authors ask whether there exists a pattern $\sigma$ for which  the complex $\I^\sigma_n$ is not pure.

In this note we find an example of such a pattern. We will show that for $\sigma=325614$ and $n=15$, the complex $\I^\sigma_n$ is not pure. 

\section{Reformulation in terms of permutation patterns}

The top-dimensional faces in $\I_n^\sigma$ correspond to $\sigma$-avoiding permutations in $\S_n$. Thus, showing that $\I_n^\sigma$ is not pure is equivalent to finding a $\sigma$-avoiding injective word $w$ over $[n]$ of length $m<n$ that is not a subsequence of a $\sigma$-avoiding injective word over $[n]$ of length $m+1$.

We can reformulate this using the following insertion operation on permutations. Given $\pi\in\S_m$ and $j\in [m+1]$, consider the $m+1$ permutations in $\S_{m+1}$ obtained by inserting $j$ into any of the $m+1$ spaces in between the entries of $\pi$, including the beginning and the end, and adding $1$ to the entries of $\pi$ greater than or equal to $j$. We say that these permutations are obtained by {\em inserting $j$ into $\pi$}. For example, inserting $j=2$ into $\pi=213$ gives the permutations $2314$, $3214$, $3124$, $3142$.

We say that $\sigma$ has the {\em extendable avoiders} property if, for every $\sigma$-avoiding permutation $\pi\in\S_m$ (for all $m$) and every $j\in[m+1]$, it is possible to insert $j$ into $\pi$ to obtain a permutation that is still $\sigma$-avoiding.

Let us show that $\sigma$ has the extendable avoiders property if and only if $\I^\sigma_n$ is pure for all $n$.
If $\sigma$ has the extendable avoiders property, then for any $\sigma$-avoiding injective word $w$ that is missing some letters from $[n]$, it is possible to insert any of the missing letters to obtain a larger $\sigma$-avoiding injective word of which $w$ is a subsequence. It follows that all the maximal faces of $\I^\sigma_n$ must be words of length $n$ (i.e., permutations).
Conversely, if $\I^\sigma_n$ is pure for all $n$, then given a $\sigma$-avoiding $\pi\in\S_m$ and $1\le j\le m+1$, consider the injective word $w$ over $[m+1]$ obtained from $\pi$ by adding $1$ to the elements greater than or equal to $j$. 
Since $\I^\sigma_{m+1}$ is pure and has $\sigma$-avoiding permutations of length $m+1$ as faces, the word $w$, which is shorter, is not a maximal face. Thus, it is possible to insert $j$ into $w$ to obtain a $\sigma$-avoiding permutation of length $m+1$.

\section{The counterexample}

\begin{theorem}\label{thm:counterexample}
The pattern $\sigma=325614$ does not have the extendable avoiders property. Specifically, letting
$$\pi=5\ 2\ 9\  7\  4\  1\  10\  3\  11\  6\  13\  14\  8\  12 \in\S_{14}$$ and $j=10$, the permutation $\pi$ avoids $\sigma$, but all $15$ permutations obtained by inserting $j$ into $\pi$ contain $\sigma$.
\end{theorem}

\begin{figure}[htb]
\centering
    \begin{tikzpicture}[scale=.5]
\def\colors{{"red","violet","green","blue","gray","olive"}}
\def\perm{{5,2,9,7,4,1,10,3,11,6,13,14,8,12}}

\draw (7.5,16) node {$\pi$};
\draw[gray,thin] (0,0) grid (15,15);
\draw[white,ultra thick] (0,0) rectangle (15,15);
\foreach \i in {1,...,14}{
	\filldraw (\i,\perm[\i-1]) circle (.18);
}
\foreach \c [count=\i] in {0,0,0,3,3,3,2,1,1,1,1,5,5,5,5}{
	\pgfmathsetmacro{\currentcolor}{\colors[\c]}
	\draw[\currentcolor] (\i-.5,9.5) circle (.17);
}
\draw[olive] (10.5,9.5) circle (.25);
\foreach \i in {3,11,12,13,14}{
	\draw[red] (\i,\perm[\i-1]) circle (.25);
}
\foreach \i in {1,2,3,6,10}{
	\draw[blue] (\i,\perm[\i-1]) circle (.35);
}
\foreach \i in {1,5,7,8,10}{
	\draw[green] (\i,\perm[\i-1]) circle (.25);
}
\foreach \i in {7,11,12,13,14}{
	\draw[violet] (\i,\perm[\i-1]) circle (.35);
}
\foreach \i in {3,4,7,9,10}{
	\draw[olive] (\i,\perm[\i-1]) circle (.45);
}
\draw (0,9.5) node[left] {$j\rightarrow$};
\begin{scope}[shift={(19,4)}]
	\draw (3.5,8) node {$\sigma$};
	\draw[gray,thin] (0,0) grid (7,7);
	\draw[white,ultra thick] (0,0) rectangle (7,7);
	\foreach \j [count=\i] in {3,2,5,6,1,4}{
	\pgfmathsetmacro{\currentcolor}{\colors[\i-1]}
	\draw[\currentcolor,thick] (\i,\j) circle (.2);
}
\end{scope}
\end{tikzpicture}
\caption{The diagrams of the permutations $\pi$ and $\sigma$ from Theorem~\ref{thm:counterexample}, illustrating how each of the possible insertions of $j$ into $\pi$ creates an occurrence of $\sigma$. The color of each insertion position indicates which entry of $\sigma$ the inserted $j$ plays.}
\label{fig:permutation}
\end{figure}
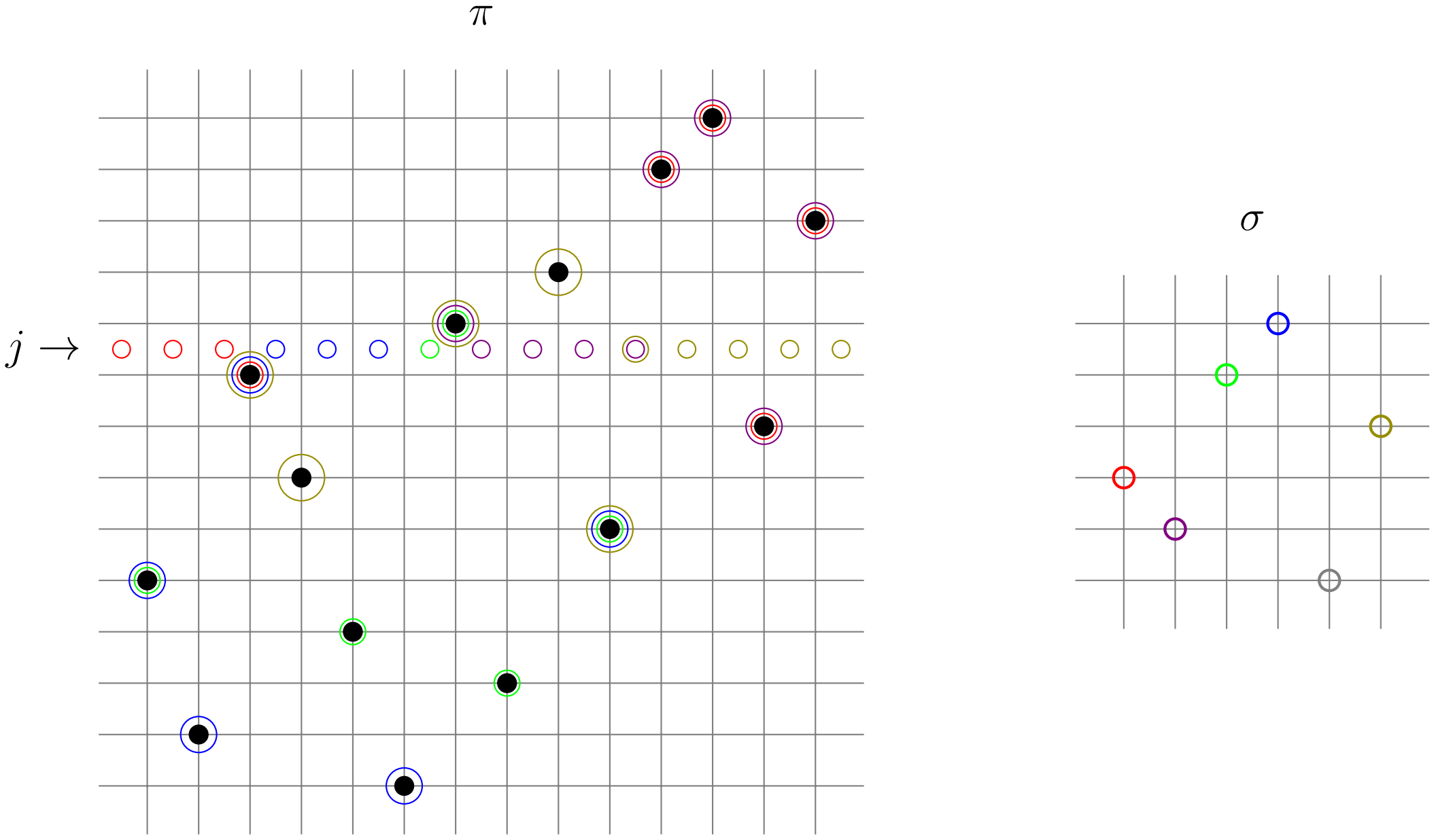

\begin{proof}
A quick computer check (or a longer check by hand) shows that $\pi$ avoids $\sigma$.
Let us now show that, for each possible insertion position, inserting $j=10$ into $\pi$ creates an occurrence of $\sigma$.
The possible positions are indicated with empty circles in a horizontal row in the diagram of $\pi$ in Figure~\ref{fig:permutation}.

If $j=10$ is inserted in any of the leftmost 3 positions, i.e., anywhere before the $9$ in $\pi$, then the subsequence 
$10\  9\  14\  15\  8\  13$ of the resulting permutation is an occurrence of $\sigma$, indicated with red circles in Figure~\ref{fig:permutation}.
If $j$ is inserted in any of the next 3 positions, i.e., between the $9$ and the $1$, then $5\ 2\ 9\ 10\  1\  6$ is an occurrence of $\sigma$, indicated with blue circles. 
If it is inserted in the next position, i.e., between the $1$ and the $10$ in $\pi$ (which becomes an $11$ after the insertion), then 
$5\  4\  10\  11\  3\  6$ is an occurrence of $\sigma$ in the resulting permutation, indicated with green circles.
If $j$ is inserted between the $10$ and the $13$, then  $11\  10\  14\  15\  8\  13$ is an occurrence of $\sigma$, indicated with violet circles.
Finally, if $j$ is inserted in any of the rightmost 4 positions, i.e., anywhere after the $13$, then 
$9\  7\  11\  12\  6\  10$ is an occurrence of $\sigma$, indicated with olive circles. (This occurrence also appears if $j$ is inserted immediately to the left of the~$13$.)
\end{proof}

\begin{corollary}
For $\sigma=325614$ and any $n\ge15$, the complex $\I_n^\sigma$ is not pure.
\end{corollary}

\begin{proof}
The injective word
$$w=5\ 2\ 9\  7\  4\  1\  11\  3\  12\  6\  14\  15\  8\  13$$
is a maximal face in $\I_{15}^\sigma$. This is because, by Theorem~\ref{thm:counterexample}, it is not possible to insert the $10$ into $w$ to obtain a $\sigma$-avoiding word, so $w$ is not a subsequence of any other $\sigma$-avoiding injective word over $[15]$.
On the other hand, $\I_{15}^\sigma$ has maximal faces of higher dimension than~$w$, since any $\sigma$-avoiding permutation in $\S_{15}$ is such a face.

The same argument extends to any $n\ge15$ by letting
$$w=5\ 2\ 9\  7\  4\  1\  (n-4)\  3\  (n-3)\  6\  (n-1)\  n\  8\  (n-2),$$
which is a maximal face in $\I_{n}^\sigma$ again by Theorem~\ref{thm:counterexample}, since every missing letter $j$ satisfies $9<j<n-4$, so inserting it gives a word with the same relative order as one of the permutations obtained by inserting $10$ into $\pi$.

\end{proof}

To conclude, let us show that the pattern $\sigma$ from Theorem~\ref{thm:counterexample} is as small as possible.

\begin{proposition}\label{prop:length5}
Every $\sigma$ of length at most $5$ has the extendable avoiders property.
\end{proposition}

\begin{proof}
By \cite[Cor.~6.4, Prop.~6.5]{EHH}, we know that if $\sigma$ starts or ends with its smallest or largest entry, or it has no consecutive ascent or no consecutive descent, then it has the extendable avoiders property. This covers all the patterns of length at most $5$ except for $21453$ and $21534$, together with their symmetries by reversal and complementation. Since the extendable avoiders property is preserved by these symmetries, it suffices to show that these two patterns have the extendable avoiders property.

For $\sigma=21453$, let $\pi\in\S_m$ be a $\sigma$-avoiding permutation and let $1\le j\le m+1$. Let $x\in\{j-1,j\}\cap[m]$. We claim that $j$ can be inserted next to the element $x$ in $\pi$. Indeed, if inserting $j$ on both sides of $x$ creates an occurrence of $\sigma$, then these occurrences must use both $j$ and $x$, so $j$ and $x$ must form the consecutive descent $21$ in one and the consecutive ascent $45$ in the other. Thus, $x$ must be the first entry of an occurrence of $1342$ and the third entry of an occurrence of $2143$ in $\pi$. But then, the first two entries of this $2143$ followed by the last three entries of this $1342$ would form an occurrence of $21453$ in $\pi$, which is a contradiction.

For $\sigma=21534$, a similar argument shows that now $x$ must be the first entry of an occurrence of $1423$ and the last entry of an occurrence of $2143$. The first two entries of this $2143$ followed by the last three entries of this $1423$ would now form an occurrence of $21534$ in $\pi$, again a contradiction.
\end{proof}

We have checked computationally that no pattern $\sigma\in\S_6$ has a $\sigma$-avoiding permutation of length less than $14$ that cannot be extended. Thus, the length $m=14$ in Theorem~\ref{thm:counterexample} is smallest possible among patterns of length~$6$.

In terms of pattern-avoiding complexes of injective words, this means that $\I_n^\sigma$ is pure for every $\sigma$ of length at most $5$ and every $n$, and also for every $\sigma\in\S_6$ and $n \le 14$.

\section*{AI Statement}

Claude Opus 5.5 was instrumental in the search for a counterexample. The author guided the search and suggested specific properties of the patterns to look for. Claude was also used to help draw Figure~\ref{fig:132poset}.
No AI has been used in the writing process, and the author assumes responsibility for all the mathematical claims in this note.

\end{document}